\documentclass[11pt,a4paper]{article}
\usepackage[T1]{fontenc}
\usepackage[utf8]{inputenc}
\usepackage{lmodern}
\usepackage{amsmath,amssymb,amsthm}
\usepackage[right=1.75cm,left=1.75cm,top=1.5cm,bottom=2cm]{geometry}
\usepackage{microtype}
\usepackage{enumerate} 
\usepackage{fourier} 
\usepackage{nccmath} 
\usepackage{tcolorbox} 
\usepackage[np]{numprint}

\npdecimalsign{\ensuremath{.}}

\newtheorem{theorem}{Theorem}
\newtheorem{lemma}{Lemma}
\newtheorem{corollary}{Corollary}

\theoremstyle{remark}
\newtheorem{remark}{Remark}

\newcommand{\R}{\mathbb R}
\newcommand{\Z}{\mathbb Z}
\newcommand{\E}{\mathcal E}
\newcommand{\rr}{\mathcal R}
\newcommand{\dom}[2]{\bigl((#1,2#1]\times(#2,2#2]\bigr) \cap \mathbb{Z}^2}
\newcommand{\tri}{\begin{scriptsize}$\triangleright$\end{scriptsize}}

\newcommand{\finpreuve}{\hfill\nobreak\hspace{0.5em}$\square$}

\renewcommand{\thefootnote}{\texttt{(\arabic{footnote})}}

\title{Integer Points Close to a Surface with Very Small Twist}
\author{Olivier Bordell\`{e}s}
\date{}

\begin{document}

\maketitle

{\let\thefootnote\relax\footnote{{\emph{2020 Mathematics Subject Classification:} Primary 11J25; Secondary 11P21, 11L07.}}}
{\let\thefootnote\relax\footnote{{\emph{Keywords:} Integer points close to a surface, four-corners method, Cauchy-Schwarz inequality, explicit constants.}}}

\begin{abstract}
We establish a fully explicit upper bound for the number of integer points $(m,n) \in (M,2M] \times (N,2N]$ such that the value $f(m,n)$ lies within a distance $\delta \in (0,1/8]$ of an integer, where $f$ is a function whose mixed partial derivative satisfies $\lambda_{1,1} \leqslant |f_{xy}(x,y)| \leqslant c_1 \lambda_{1,1}$. Using an elementary approach combining a four-corners lemma, an anisotropic block decomposition, and the Cauchy--Schwarz inequality, we obtain a bound with main term $\ll MN\lambda_{1,1}^{1/3}$ and fully explicit constants, requiring no restriction on the aspect ratio $M/N$. By dyadic decomposition, we deduce an explicit bound for the double sum $\sum_{m,n} \min(H, \|f(m,n)\|^{-1})$.
\end{abstract}

\section{Introduction}

\subsection{Motivation}

\noindent
Counting integer points lying close to a plane curve or a surface is a classical problem in analytic number theory, closely connected to exponential sum estimates and Diophantine inequalities via van der Corput's method \cite{vdC, GK}. In dimension $1$, for a function $f \in C^2([N, 2N])$ whose second derivative satisfies $|f^{\, \prime \prime}(x)| \asymp \lambda_2$, a fundamental result of Branton and Sargos \cite{BS94} establishes that the number $\rr = \rr(f,N,\delta)$ of integers $n \in (N, 2N]$ such that $\left \|f(n)\right \| < \delta$, with $0 < \delta \leqslant \frac{1}{4}$, does not exceed
\begin{equation}
   \rr \ll N\lambda_2^{1/3} + N\delta + \left(\mfrac{\delta}{\lambda_2}\right)^{1/2} + 1 \label{eq:Branton-Sargos}
\end{equation}
where the exponent $1/3$ is optimal under this sole curvature hypothesis. Branton and Sargos did not provide any explicit constants for their result, but these can be calculated by carefully following their exposition.

\medskip

\noindent
Extending this type of result to dimension $2$ for a surface $z = f(x,y)$ has been the subject of numerous works. Now setting $ \rr = \rr(f,M,N, \delta) $ for the number of $ (m,n) \in \dom{M}{N} $ satisfying $\left \|f(m,n) \right \| < \delta$, one can estimate this quantity by finite difference and interpolation determinant methods of Huxley and Sargos \cite{HS95, HS06} or Filaseta and Trifonov \cite{filtri96}, or exponential sum methods via the Erd\H{o}s-Vaaler inequality
$$\rr \ll \frac{MN}{H} + \frac{1}{H} \sum_{h \leqslant H} \left | \sum_{M < m \leqslant 2M} \ \sum_{N < n \leqslant 2N} e \left( h f(m,n) \right)  \right |$$
where $H$ is any parameter satisfying $1 \leqslant H \ll \delta^{-1}$ and $e(x) :=e^{2 i \pi x}$ as usual. However, these results generally assume simultaneous control over several partial derivatives~---~in particular $f_{xx}$, $f_{xy}$, $f_{yy}$, and the Hessian $\left( f_{xx}f_{yy} - f_{xy}^2 \right)$~---~or impose restrictions on the aspect ratio $M/N$. Furthermore, applying theorems dealing with multiple exponential sums is often tricky, as the assumptions to be verified are not always easy to check, even for the simple “monomial” case. Also, as pointed out by Liu in \cite[Remark~1]{liu07}, some theorems found in standard literature appear to have significant flaws, forcing experts to use them with great caution.  

\medskip

\noindent
Thus, the purpose of this note is to establish an explicit two-dimensional analogue of \eqref{eq:Branton-Sargos} with minimal assumptions about the function $f$, namely under the sole hypothesis that the mixed partial derivative $f_{xy}$ is bracketed between $\lambda_{1,1}$ and $c_1 \lambda_{1,1}$, with no condition on the pure derivatives $f_{xx}$ and $f_{yy}$ nor on the relative size of $M$ and $N$. The invariance of this hypothesis under the addition of separated functions $\phi(x) + \varpi(y)$ precludes any appeal to convexity along the axes; our proof relies solely on a four-corners lemma, an anisotropic block decomposition, and the Cauchy--Schwarz inequality, while providing fully explicit numerical constants.

\medskip

\noindent
In the second part of this work, Theorem~\ref{th:points_ent} will be applied to derive a completely explicit upper bound for the double sums
$$\sum_{M < m \leqslant 2M} \sum_{N < n \leqslant 2N} \min\left(H, \frac{1}{\left \|f(m,n) \right \|}\right).$$
Such sums arise naturally when estimating $\sum_{N < n \leqslant 2N} \psi(f(n))$, where $\psi(x) := \{x\} - \frac{1}{2}$ denotes the first periodic Bernoulli function \cite{Bor21}. 

\subsection{Main result}

\noindent
Let $M,N \geqslant 1$ be integers, $0 < \delta \leqslant \frac{1}{8}$ and $f : [M,2M] \times [N,2N] \to \R$ be a function. Denote by $\|x\|$ the distance from $x \in \R$ to its nearest integer, and set
$$\E = \E(f,M,N, \delta) := \Bigl\lbrace (m,n) \in \dom{M}{N} : \left\| f(m,n) \right\| < \delta \Bigr\rbrace \quad \textrm{and} \quad \rr = \rr(f,M,N, \delta) := \left|\E \right|.$$

\begin{tcolorbox}
\begin{theorem}
\label{th:points_ent}
Let $M, N \geqslant 1$ be integers and $0 < \delta \leqslant \frac{1}{8}$. Let $f \colon [M, 2M] \times [N, 2N] \to \mathbb{R}$ be any function satisfying the following conditions:
\begin{enumerate}[\tri]
    \item For every $y \in [N, 2N]$, $x \mapsto f(x, y)$ is continuous on $[M, 2M]$ and differentiable on $(M, 2M)$;
    \item For every $x \in (M, 2M)$, $y \mapsto f_x(x, y)$ is continuous on $[N, 2N]$ and differentiable on $(N, 2N)$;
    \item There exist $\lambda_{1,1} > 0$ and $c_1 \geqslant 1$ such that, for all $(x, y) \in (M, 2M) \times (N, 2N)$, we have
    $$\lambda_{1,1} \leqslant |f_{xy}(x, y)| \leqslant c_1 \lambda_{1,1}$$
    where $f_{xy}(x, y) := \frac{\partial^2 f}{\partial x \partial y}(x, y)$.
\end{enumerate}
Set $\mathcal{L} := |\log(2c_1\lambda_{1,1})|$, $q_0 := \frac{2e}{3} + \sqrt{\frac{6}{e}} \approx 3.3$, and $q_1 := \frac{4e}{3} + \sqrt{\frac{12}{e}} \approx 5.725$. Then we have
$$\rr \leqslant q_0 MN (2c_1\lambda_{1,1})^{1/3} + N\sqrt{M} + M + \mfrac{8}{\sqrt{3}} (2c_1\delta)^{1/2} \Bigl( MN + \lambda_{1,1}^{-1/3}\bigl(M\sqrt{N} + N\sqrt{M}\bigr) + \lambda_{1,1}^{-1/2}\sqrt{MN} \Bigr) \mathcal{L}^{1/2}.$$
Furthermore, if $\max(M, N) \geqslant (2c_1\lambda_{1,1})^{-2/3}$, $\min(M, N) \geqslant (2c_1\lambda_{1,1})^{-1/3}$, and $f$ also satisfies the symmetric hypotheses in $(y, f_y, f_{yx})$, then we have
$$\rr \leqslant q_1 MN (2c_1\lambda_{1,1})^{1/3} + \mfrac{16}{\sqrt{3}} MN (2c_1\delta)^{1/2} \mathcal{L}^{1/2}.$$
\end{theorem}
\end{tcolorbox}

\begin{small}
\begin{remark}
\label{re:C^2}
In the particular case where $f \in C^2\bigl([M,2M] \times [N,2N]\bigr)$, the first two conditions of Theorem~\ref{th:points_ent} as well as their symmetric counterparts are satisfied, and Schwarz's theorem ensures the equality $f_{yx} = f_{xy}$ on $[M, 2M] \times [N, 2N]$. Thus, for a $C^2$ function, the sole hypothesis $\lambda_{1,1} \leqslant |f_{xy}(x, y)| \leqslant c_1 \lambda_{1,1}$ suffices to guarantee both upper bounds of Theorem~\ref{th:points_ent}, as well as those of Corollary~\ref{cor:application}.
\end{remark}
\end{small}

\section{Proof}

\noindent
In what follows, we set $ \rho:=2c_1\lambda_{1,1} $. Note first that, if $\rho \geqslant \mfrac{1}{27}$, we have $q_0 MN\rho^{1/3} \geqslant \frac{q_0}{3} MN > MN \geqslant \rr$. We assume henceforth that

\begin{equation}
   0 < \rho < \mfrac{1}{27}. \label{eq:hyp}
\end{equation}
We will also define the following two numbers

\begin{equation}
   A_1 := \mfrac{1}{2c_1\lambda_{1,1}} = \rho^{-1} \quad \textrm{and} \quad A_2 := \mfrac{4\delta}{\lambda_{1,1}} = \left( 8c_1 \right) \delta \rho^{-1}. \label{eq:a_1-a_2}
\end{equation}

\subsection{The four-corners lemma}

\begin{tcolorbox}
\begin{lemma}[Four corners]
\label{le:4_corners}
Under the hypotheses of Theorem~\ref{th:points_ent}, let $(m,n) \in \Z^2$ and $(a,b) \in \left( \Z_{\geqslant 1}\right)^{2}$ such that $ (m,n) $, $ (m+a,n) $, $ (m,n+b) $, and $ (m+a,n+b) \in \E $. Then we have
$$ ab < A_2 \quad \text{or} \quad ab > A_1.$$
\end{lemma}
\end{tcolorbox}

\begin{proof}
\noindent
Consider the rectangular difference
$$\Delta=f(m+a,n+b) - f(m+a,n) - f(m,n+b) + f(m,n).$$
Since $ (m,n) $, $ (m+a,n) $, $ (m,n+b) $, and $ (m+a,n+b) \in \E $, there exist $\ell \in \Z$ and $\delta_1 \in \R$ such that
$$\Delta = \ell + \delta_1 \quad \textrm{and} \quad |\delta_1| < 4\delta \leqslant \mfrac{1}{2}.$$

\noindent
On the other hand, the hypotheses of Theorem~\ref{th:points_ent} apply by restriction to the subrectangle $[m,m+a] \times [n,n+b]$ of $[M,2M] \times [N,2N]$. The rectangular mean value theorem, which can be found in \cite{bog34} or \cite[Proposition~3.11]{gho09}, then guarantees the existence of a point $(\alpha,\beta) \in (m,m+a) \times (n,n+b)$ such that 
$$\Delta = ab f_{xy}(\alpha,\beta).$$
Thus, there exist $\ell \in \Z$ and $\delta_1 \in \R$ such that $|\delta_1| < 4\delta \leqslant \mfrac{1}{2}$ and
$$\ell + \delta_1 = a b f_{xy}(\alpha,\beta).$$
\begin{enumerate}[\tri]
\item If $\ell=0$, then $ ab \lambda_{1,1} \leqslant a b \left| f_{xy}(\alpha,\beta) \right| = |\delta_1| < 4\delta $, whence $ ab < \mfrac{4 \delta}{\lambda_{1,1}} = A_2 $.
\item If $\ell \ne 0$, then $ |\ell + \delta_1| \geqslant 1 - |\delta_1| > \mfrac{1}{2} $, whence $\mfrac{1}{2} < a b \left| f_{xy}(\alpha,\beta) \right| \leqslant c_1 ab \lambda_{1,1}$, so that $ ab > \mfrac{1}{2c_1\lambda_{1,1}} = A_1 $.
\end{enumerate}
This completes the proof.
\end{proof}

\subsection{A combinatorial lemma}

\begin{tcolorbox}
\begin{lemma}
\label{le:comb}
Let $E$ be a finite subset of a product $A \times B$, where $A$ is an arbitrary set and $B$ is a totally ordered set. Let $w : A \to \mathbb{C}$ be an arbitrary function. For every $n \in B$, set $E_n := \{m \in A : (m,n) \in E \}$. Then
$$\sum_{m \in A} w(m) \left(\sum_{n \in B} \mathbf{1}_{E}(m,n)\right)^2 = \sum_{(m,n) \in E} w(m) + 2 \sum_{\substack{n, n^{\, \prime} \in B \\ n < n^{\, \prime}}} \ \sum_{m \in E_n \cap E_{n^{\, \prime}}} w(m).$$
\end{lemma}
\end{tcolorbox}

\begin{proof}
First, since $E$ is finite, the projections of $E$ onto $A$ and onto $B$ are finite. Thus, all the sums written above have only finitely many nonzero terms and are therefore well-defined. For each fixed $m \in A$, we expand the square of the inner sum:
\begin{align*}
   \left(\sum_{n \in B} \mathbf{1}_{E}(m,n)\right)^2 &= \sum_{(n, n^{\, \prime}) \in B^2} \mathbf{1}_{E}(m,n) \mathbf{1}_{E}(m,n^{\, \prime}) \\
   & = \sum_{n \in B} \mathbf{1}_{E}(m,n)^2 + \sum_{\substack{n, n^{\, \prime} \in B \\ n < n^{\, \prime}}} \mathbf{1}_{E}(m,n) \mathbf{1}_{E}(m,n^{\, \prime}) + \sum_{\substack{n, n^{\, \prime} \in B \\ n > n^{\, \prime}}} \mathbf{1}_{E}(m,n) \mathbf{1}_{E}(m,n^{\, \prime}) \\
   & = \sum_{n \in B} \mathbf{1}_{E}(m,n) + 2 \sum_{\substack{n, n^{\, \prime} \in B \\ n < n^{\, \prime}}} \mathbf{1}_{E}(m,n) \mathbf{1}_{E}(m,n^{\, \prime}).
\end{align*}
Multiplying by $w(m)$ and summing over $m \in A$ yields
\begin{align*}
   \sum_{m \in A} w(m) \left(\sum_{n \in B} \mathbf{1}_{E}(m,n)\right)^2 & = \sum_{m \in A} \sum_{n \in B} w(m) \mathbf{1}_{E}(m,n) + 2 \sum_{m \in A} \ \sum_{\substack{n, n^{\, \prime} \in B \\ n < n^{\, \prime}}} w(m) \mathbf{1}_{E}(m,n) \mathbf{1}_{E}(m,n^{\, \prime}) \\
   & = \sum_{(m,n) \in E} w(m) + 2 \sum_{\substack{n, n^{\, \prime} \in B \\ n < n^{\, \prime}}} \ \sum_{m \in A} w(m) \mathbf{1}_{E}(m,n) \mathbf{1}_{E}(m,n^{\, \prime}) \\
   & = \sum_{(m,n) \in E} w(m) + 2 \sum_{\substack{n, n^{\, \prime} \in B \\ n < n^{\, \prime}}} \ \sum_{m \in E_n \cap E_{n^{\, \prime}}} w(m)
\end{align*}
where in the last line we used the fact that, for all $m \in A$ and $n, n^{\, \prime} \in B$, the product $\mathbf{1}_{E}(m,n) \mathbf{1}_{E}(m,n^{\, \prime})$ equals $1$ if and only if $(m,n) \in E$ and $(m,n^{\, \prime}) \in E$, which by definition is equivalent to $m \in E_n \cap E_{n^{\, \prime}}$.
\end{proof}

\subsection{Proof of Theorem~\ref{th:points_ent}}

\subsubsection{First bound}

\noindent
We begin by establishing a bound valid for two integer parameters $X,Y \geqslant 1$ satisfying $XY \leqslant (2c_1\lambda_{1,1})^{-1}$. To this end, fix integers $X,Y \geqslant 1$ such that $XY \leqslant A_1$, and set
$$r := \left\lceil \mfrac{M}{X} \right\rceil \quad \textrm{and} \quad s := \left\lceil \mfrac{N}{Y} \right\rceil.$$
Now partition $(M,2M]\cap\Z$ into consecutive intervals $I_1,\ldots,I_r$ such that $X_i:= \left |I_i \right | \leqslant X$, and similarly partition $(N,2N]\cap\Z$ into consecutive intervals $J_1,\ldots,J_s$ such that $Y_j:= \left |J_j \right | \leqslant Y$. Thus,
$$\sum_{i=1}^{r} X_i = M, \quad \sum_{j=1}^{s} Y_j=N, \quad X_i \leqslant X \quad \textrm{and} \quad Y_j\leqslant Y.$$
For each block $I_i\times J_j$, set
\begin{enumerate}[\tri]
   \item $\forall n \in J_j$, $E_{i,j,n}:= \bigl\{ m \in I_i : (m,n) \in \E \bigr\}$,
   \item $\forall m \in I_i$, $F_{i,j,m}:= \bigl\{n \in J_j : (m,n) \in \E \bigr\} $,
\end{enumerate}
and define
$$P_{ij}:=\sum_{n\in J_j} \left| E_{i,j,n} \right | = \sum_{m\in I_i} \left| F_{i,j,m} \right| \quad \textrm{and} \quad Q_{ij}:=\sum_{\substack{n,n^{\, \prime}\in J_j \\ n < n^{\, \prime}}} \left|E_{i,j,n}\cap E_{i,j,n^{\, \prime}} \right|.$$
The quantity $P_{ij}$ counts the points of $\E$ in the block $I_i\times J_j$. By Lemma~\ref{le:comb} applied with $w(m)=1$, $A = I_i$, $B = J_j$, $E = \E$, and hence $E_n = E_{i,j,n}$, we derive
$$\sum_{m\in I_i}\left| F_{i,j,m} \right|^2 = P_{ij}+2Q_{ij}.$$
By the Cauchy--Schwarz inequality, it follows that
$$P_{ij}^2 = \left( \sum_{m\in I_i} \left| F_{i,j,m} \right| \right)^{2} \leqslant \left( \sum_{m\in I_i} 1 \right) \left( \sum_{m\in I_i}\left| F_{i,j,m} \right|^2 \right) = X_i(P_{ij}+2Q_{ij}),$$
whence we deduce that
$$P_{ij} \leqslant X_i+\sqrt{2X_iQ_{ij}}.$$
We now bound $Q_{ij}$ from above. Fix $n<n^{\, \prime}$ in $J_j$ and set $d := n^{\, \prime} - n$ and $G = G_{i,j,n,n^{\, \prime}} := \left |E_{i,j,n}\cap E_{i,j,n^{\, \prime}} \right |$. If $G \geqslant 2$, the extreme elements of this intersection are separated by an integer $a \geqslant G-1$. Together with the two ordinates $n,n^{\, \prime}$, they form the four corners of a rectangle of points in $\E$. Since $a \leqslant X_i-1$ and $d \leqslant Y_j-1$, we have
$$ad < XY \leqslant A_1.$$
Lemma~\ref{le:4_corners} therefore forces $ad < A_2$, and consequently
$$G \leqslant a + 1 \leqslant \frac{A_2}{d}+1.$$
This last bound remains valid for $G=0$ or $G=1$. For a fixed difference $d$, there are exactly $Y_j-d$ pairs $(n,n^{\, \prime})$ with $n^{\, \prime} - n = d$: indeed, for a fixed integer $d \in \{1, \dots, Y_j - 1\}$, since $J_j$ is an interval of consecutive integers of cardinality $Y_j$, we can write it in the form $J_j = \{n_0, n_0 + 1, \dots, n_0 + Y_j - 1\}$. A pair $(n, n^{\, \prime}) \in J_j^2$ then satisfies $n^{\, \prime} - n = d$ if and only if $n^{\, \prime} = n + d$ and $n_0 \leqslant n \leqslant n_0 + Y_j - 1 - d$, which yields exactly $(n_0 + Y_j - 1 - d) - n_0 + 1 = Y_j - d$ pairs. Thus,
$$Q_{ij} \leqslant \medop \sum_{d=1}^{Y_j-1}(Y_j-d) \left(\mfrac{A_2}{d}+1\right) \leqslant \mfrac{1}{2} Y_j^2 + A_2 Y_j (1+\log Y_j).$$
The last inequality also holds when $Y_j=1$, as the sums are empty. It follows that
$$P_{ij} \leqslant X_i + \sqrt{X_iY_j^2 + 2 A_2 X_i Y_j (1 + \log Y_j)} \leqslant X_{i} + Y_j\sqrt{X_i} + \sqrt{X_iY_j} \: \sqrt{2A_2(1+\log Y)}.$$
Using $\displaystyle \medop \sum_{i=1}^{r} X_i = M$, $\displaystyle \medop \sum_{i=1}^{r} \sqrt{X_i} \leqslant \sqrt{r} \sqrt{\medop \sum_{i=1}^{r} X_i} = \sqrt{rM}$, and similarly $\displaystyle \medop \sum_{i=1}^{r} \medop \sum_{j=1}^{s} \sqrt{X_iY_j} \leqslant \sqrt{rsMN}$, we obtain
\begin{equation}
 \rr = \sum_{i=1}^{r} \, \sum_{j=1}^{s} P_{ij} \leqslant M \left\lceil \mfrac{N}{Y} \right\rceil + N\sqrt{M \left\lceil \mfrac{M}{X} \right\rceil} + \sqrt{MN \left\lceil \mfrac{M}{X} \right\rceil \left\lceil \mfrac{N}{Y} \right\rceil} \sqrt{2A_2(1+\log Y)}. \label{eq:exacte_1}
\end{equation}

\noindent
The inequality $\lceil t\rceil \leqslant t+1$ yields

\begin{equation}
   \rr \leqslant \frac{MN}{Y} +  \frac{MN}{\sqrt X} + M + N \sqrt M + \left( \frac{MN}{\sqrt{XY}} + N \sqrt{\frac{M}{Y}} + M \sqrt{\frac{N}{X}} + \sqrt{MN} \right) \sqrt{2 A_2 (1 + \log Y)} . \label{eq:exacte_2}
\end{equation}

\noindent
Now choose $X = \left \lfloor \frac{e}{3} A_1^{2/3} \right \rfloor$ and $Y = \left \lfloor \frac{3}{e} A_1^{1/3} \right \rfloor$. Since $0 < \rho < \frac{1}{27}$, we have $A_1 = \rho^{-1} > 27$, and hence
$$ \mfrac{e}{6} A_1^{2/3} \leqslant X \leqslant \mfrac{e}{3} A_1^{2/3} \quad \textrm{and} \quad \mfrac{3}{2e} A_1^{1/3} \leqslant Y \leqslant \mfrac{3}{e} A_1^{1/3}.$$
In particular, $XY \leqslant A_1$ as required. First, we have
$$\frac{MN}{Y} +  \frac{MN}{\sqrt X} + M + N \sqrt M \leqslant q_0 MN A_1^{-1/3} + M + N \sqrt M$$
where $q_0 := \mfrac{2e}{3} + \sqrt{\mfrac{6}{e}}$. Moreover, since $A_1 > 27$, we have
$$1 + \log Y \leqslant \mfrac{1}{3} \log A_1 + \log 3 < \mfrac{2}{3} \log A_1 = \mfrac{2}{3} \log \left( \mfrac{1}{\rho} \right).$$
Since $A_2 = \left( 8c_1 \right) \delta \rho^{-1}$ by \eqref{eq:a_1-a_2}, it follows that
$$\sqrt{2 A_2 (1 + \log Y)} \leqslant \mfrac{4}{\sqrt 3} \, (2c_1)^{1/2}\left( \mfrac{\delta}{\rho} \right)^{1/2} \mathcal{L}^{1/2}.$$
Finally, the four terms inside the parentheses of \eqref{eq:exacte_2} satisfy
\begin{align*}
  \frac{MN}{\sqrt{XY}} + N \sqrt{\frac{M}{Y}} + M \sqrt{\frac{N}{X}} + \sqrt{MN} & \leqslant 2 MN A_1^{-1/2} +  \mfrac{\sqrt{6e}}{3}  \, A_1^{-1/6} N \sqrt{M} + \sqrt{\mfrac{6}{e}} \, A_1^{-1/3} M \sqrt{N} + \sqrt{MN} \\
   &\leqslant 2 MN \rho^{1/2} + \mfrac{3}{2} \left( N \sqrt{M} \rho^{1/6} + M \sqrt{N} \rho^{1/3}\right) + \sqrt{MN} \\
   & \leqslant 2 MN \rho^{1/2} + \mfrac{3}{2} \rho^{1/6} \left( N \sqrt{M}  + M \sqrt{N} \right) + \sqrt{MN}
\end{align*}
where we used \eqref{eq:hyp} in the last line. Inserting these estimates in \eqref{eq:exacte_2}, we get
$$\rr \leqslant q_0 MN \rho^{1/3} + M + N \sqrt M + \mfrac{4}{\sqrt 3} \, (2c_1 \delta)^{1/2} \Biggl( 2 MN + \mfrac{3}{2} \rho^{-1/3} \left( N \sqrt{M}  + M \sqrt{N} \right) + \rho^{-1/2}\sqrt{MN} \Biggr) \mathcal{L}^{1/2}$$
which yields the first bound of Theorem~\ref{th:points_ent} upon substituting $\rho = 2c_1\lambda_{1,1}$. \qed

\subsubsection{Second bound}

\noindent
In this section, assume that $\max(M,N) \geqslant \rho^{-2/3}$ and $\min(M,N) \geqslant \rho^{-1/3}$. Since the hypotheses of Theorem~\ref{th:points_ent} and the quantity $\mathcal{R}(f,M,N,\delta)$ are symmetric in $(M,x)$ and $(N,y)$, we may suppose without loss of generality that $M \geqslant N$. We then have
$$M = \max(M,N) \geqslant \rho^{-2/3} \geqslant \mfrac{3}{e} X > X \quad \text{and} \quad N = \min(M,N) \geqslant \rho^{-1/3} \geqslant \mfrac{e}{3} Y > \mfrac{1}{2} Y$$
so that $\mfrac{M}{X} > 1$ and $\mfrac{N}{Y} > \frac{1}{2}$, whence
$$\left\lceil \mfrac{M}{X} \right\rceil \leqslant \mfrac{2M}{X} \quad \textrm{and} \quad \left\lceil \mfrac{N}{Y} \right\rceil \leqslant \mfrac{2N}{Y}.$$
Substituting these estimates into \eqref{eq:exacte_1}, we derive
\begin{align*}
   \rr &\leqslant \mfrac{2MN}{Y} + \mfrac{\sqrt{2}\,MN}{\sqrt{X}} + \mfrac{2MN}{\sqrt{XY}}\sqrt{2A_2(1+\log Y)} \\
       &\leqslant q_1 MN\rho^{1/3} + \mfrac{16}{\sqrt{3}} \, MN(2c_1\delta)^{1/2}\mathcal{L}^{1/2}
\end{align*}
where $q_1 := \mfrac{4e}{3} + \sqrt{\mfrac{12}{e}}$. \finpreuve

\begin{small}
\begin{remark}[Connection with the K\H{o}v\'{a}ri--S\'{o}s--Tur\'{a}n theorem]
\label{re:KST}
The preceding argument can be interpreted as a quantitative variant of the path-of-length-$2$ counting method appearing in the proof of the K\H{o}v\'{a}ri--S\'{o}s--Tur\'{a}n theorem \cite{KST54} for $C_4$-free bipartite graphs. Indeed, considering the bipartite graph with parts $I_i$ and $J_j$ whose edges correspond to pairs $(m,n) \in \E$, the quantity $Q_{ij}$ counts the pairs of vertices in $J_j$ sharing a common neighbor. The four-corners lemma (Lemma~\ref{le:4_corners}) does not guarantee the complete absence of $C_4$ cycles, but imposes an arithmetic constraint on their dimensions: any such cycle satisfies $ab < A_2$. The resulting upper bound on $Q_{ij}$ thus constitutes a quantitative variant of the $C_4$-free argument of K\H{o}v\'{a}ri--S\'{o}s--Tur\'{a}n, adapted to the geometric structure of the problem.
\end{remark}
\end{small}

\section{Applications}

\subsection{A useful sum in number theory}

\begin{tcolorbox}
\begin{corollary}
\label{cor:application}
Let $M, N, H \geqslant 1$ be integers with $H \geqslant 8$, and let $f : [M,2M] \times [N,2N] \to \mathbb{R}$ be a function satisfying the hypotheses of Theorem~\ref{th:points_ent}. Then
\begin{align*}
   \sum_{M < m\leqslant 2M} \sum_{N < n\leqslant 2N} \min \left( H,\frac{1}{\left\| f(m,n) \right\|} \right) & \leqslant 16MNH\bigl(2c_1\lambda_{1,1}\bigr)^{1/3} + 4H\bigl(N\sqrt{M} + M \bigr) \\
   & \hspace*{1cm} + 38(2c_1 H)^{1/2}\Bigl(MN + \bigl(M\sqrt{N} + N\sqrt{M}\bigr)\lambda_{1,1}^{-1/3} + \sqrt{MN}\,\lambda_{1,1}^{-1/2}\Bigr) \mathcal{L}^{1/2}
\end{align*}
where $\mathcal{L} := \left| \log \bigl( 2c_1\lambda_{1,1} \bigr) \right|$. Moreover, if $\max(M,N) \geqslant (2c_1\lambda_{1,1})^{-2/3}$, $\min(M,N) \geqslant (2c_1\lambda_{1,1})^{-1/3}$, and $f$ also satisfies the symmetric hypotheses of Theorem~\ref{th:points_ent}, then
$$\sum_{M<m\leqslant 2M} \, \sum_{N<n\leqslant 2N} \min\!\left(H, \frac{1}{\left\| f(m,n) \right\|}\right) \leqslant 24 MNH(2c_1\lambda_{1,1})^{1/3} + 67 MN(2c_1 H)^{1/2}\mathcal{L}^{1/2}.$$
\end{corollary}
\end{tcolorbox}

\begin{small}
\begin{remark}
For $1 \leqslant H < 8$, we have the trivial bound $S \leqslant HMN$.
\end{remark}
\end{small}

\begin{proof}
Recall that $\rho := 2c_1\lambda_{1,1}$, for which we assume~\eqref{eq:hyp}, otherwise the trivial bound $S \leqslant HMN < 16HMN\rho^{1/3}$ is stronger than that of the corollary. Set also $\mathcal{L} := |\log\rho|$, and let
$$S := \sum_{M < m \leqslant 2M} \sum_{N < n \leqslant 2N} \min\!\left(H, \frac{1}{\left\| f(m,n) \right\|}\right).$$
Setting $K := \left\lfloor \frac{\log H}{\log 2} \right\rfloor \geqslant 3$ since $H \geqslant 8$, we have $2^{K-3}H^{-1} \leqslant \frac{1}{8}$ and $2^{K-3}H^{-1} > \frac{1}{16}$. Splitting according to whether $\left\| f(m,n) \right\| < H^{-1}$, $2^{k-1}H^{-1} \leqslant \left\| f(m,n) \right\| < 2^k H^{-1}$ for $1 \leqslant k \leqslant K-3$, or $\left\| f(m,n) \right\| \geqslant 2^{K-3}H^{-1} > \frac{1}{16}$, dyadic decomposition yields
$$\mfrac{S}{H} = \sum_{M < m \leqslant 2M} \sum_{N < n \leqslant 2N} \min\!\left(1, \mfrac{1}{H\left\| f(m,n) \right\|}\right) \leqslant \mfrac{16MN}{H} + 2 \sum_{k=0}^{K-3} 2^{-k} \rr\left(f, M, N, 2^k H^{-1}\right).$$
The first bound of Theorem~\ref{th:points_ent}, applied with $\delta_k := 2^k H^{-1} \leqslant \frac{1}{8}$, $q_0 < 4$, and $\frac{8}{\sqrt{3}} < 5$, yields
$$\rr (f, M, N, \delta_k) \leqslant 4MN\rho^{1/3} + N\sqrt{M} + M + 5(2c_1\delta_k)^{1/2}\Bigl(MN + \rho^{-1/3}\bigl(M\sqrt{N} + N\sqrt{M}\bigr) + \rho^{-1/2}\sqrt{MN}\Bigr)\mathcal{L}^{1/2}.$$
Substituting this estimate and using $\sum_{k=0}^{K-3} 2^{-k} < 2$ as well as $\sum_{k=0}^{K-3} 2^{-k/2} < 2 + \sqrt{2} < \frac{7}{2}$, we obtain
$$\mfrac{S}{H} \leqslant \mfrac{16MN}{H} + 4\Bigl( 4MN\rho^{1/3} + N\sqrt{M} + M \Bigr) + 35(2c_1 H^{-1})^{1/2}\Bigl(MN + \rho^{-1/3}\bigl(M\sqrt{N} + N\sqrt{M}\bigr) + \rho^{-1/2}\sqrt{MN}\Bigr)\mathcal{L}^{1/2}.$$
Since $H \geqslant 8$, $c_1 \geqslant 1$, and $\mathcal{L} > \log 27$, we have $2c_1 H \mathcal{L} > 50$, whence
$$\mfrac{16MN}{H} < \mfrac{16}{7}(2c_{1}H^{-1})^{1/2}MN\mathcal{L}^{1/2}.$$
Inserting this bound into the $MN$-term, multiplying through by $H$, substituting $\rho = 2c_1\lambda_{1,1}$, and using $35 + \frac{16}{7} < 38$ together with $(2c_1)^{-1/2} < (2c_1)^{-1/3} < 1$ (since $2c_1 \geqslant 2$), the result follows. The second upper bound is obtained identically by plugging the second estimate of Theorem~\ref{th:points_ent} into the above dyadic decomposition with $q_1 < 6$, summing over $k$, and using $\frac{112}{\sqrt{3}} + \frac{16}{7} < 67$.
\end{proof}

\subsection{Application to a useful function}

\noindent
As an example, we give below an application of Corollary~\ref{cor:application} to the function $f(m,n) = X m^{\alpha} n^{\beta}$, which is widely used in numerous problems in analytic number theory.

\begin{tcolorbox}
\begin{corollary}
\label{cor:application_bis}
Let $M, N, H \geqslant 1$ be integers with $H \geqslant 8$, $X > 0$, and $\alpha, \beta \in \mathbb{R}$ such that $\alpha \beta \ne 0$. Set $c_{\alpha,\beta} := 2|\alpha\beta| \max \bigl(1, 2^{\alpha-1} \bigr)\max \bigl( 1, 2^{\beta-1} \bigr)$ and $\mathcal{L} := \left|\log\left( c_{\alpha,\beta} X M^{\alpha-1} N^{\beta-1}\right)\right|$. Then
\begin{align*}
   & \sum_{M < m \leqslant 2M} \sum_{N < n \leqslant 2N} \min\left(H, \frac{1}{\left\| X m^\alpha n^\beta \right\|}\right) \\
   &  \hspace*{1cm} \ll_{\alpha,\beta} \ H X^{1/3} M^{\frac{\alpha+2}{3}} N^{\frac{\beta+2}{3}} + H\left(M^{1/2} N + M \right) \\
   & \hspace*{2cm} + H^{1/2}\left(M N + X^{-1/3}\left(M^{\frac{4-\alpha}{3}} N^{\frac{5-2\beta}{6}} + M^{\frac{5-2\alpha}{6}} N^{\frac{4-\beta}{3}}\right) + X^{-1/2} M^{\frac{2-\alpha}{2}} N^{\frac{2-\beta}{2}}\right)\mathcal{L}^{1/2}.
\end{align*}
Moreover, if $\max(M,N) \geqslant \left(c_{\alpha,\beta}X M^{\alpha-1} N^{\beta-1}\right)^{-2/3}$ and $\min(M,N) \geqslant \left(c_{\alpha,\beta} X M^{\alpha-1} N^{\beta-1}\right)^{-1/3}$, then
$$\sum_{M < m \leqslant 2M} \sum_{N < n \leqslant 2N} \min\left(H, \frac{1}{\left\| X m^\alpha n^\beta \right\|}\right) \ll_{\alpha,\beta} H X^{1/3} M^{\frac{\alpha+2}{3}} N^{\frac{\beta+2}{3}} + H^{1/2} M N \mathcal{L}^{1/2}.$$
\end{corollary}
\end{tcolorbox}

\begin{small}
\begin{remark}
It is worth noting that the only condition required on the exponents in Corollary~\ref{cor:application_bis} is $\alpha\beta \neq 0$. In contrast, methods based on two-dimensional exponential sums and the theory of exponent pairs (see, e.g.,~\cite{GK}) generally impose much more restrictive conditions on $(\alpha,\beta)$ to ensure the non-vanishing of pure partial derivatives or of certain higher-order Jacobian and Hessian determinants. For instance, the case $\alpha = 1$, or $\beta = 1$, identically annihilates the derivative $f_{xx}$, respectively $f_{yy}$, whereas the relation $\alpha + \beta = 1$ causes the Hessian $f_{xx}f_{yy} - f_{xy}^2$ to vanish, making standard two-dimensional second-derivative tests inapplicable. Corollary~\ref{cor:application_bis} covers all of these degenerate regimes without any additional assumption.
\end{remark}
\end{small}

\begin{proof}
The function $f(x,y) := X x^\alpha y^\beta$ is of class $C^\infty$ on $[M,2M] \times [N,2N]$ and satisfies
$$|f_{xy}(x,y)| = |\alpha\beta| X x^{\alpha-1} y^{\beta-1}$$
for all $(x,y) \in (M,2M) \times (N,2N)$. We therefore have $\lambda_{1,1} \leqslant |f_{xy}(x,y)| \leqslant c_1 \lambda_{1,1}$ with
$$\lambda_{1,1} := |\alpha\beta| \min\bigl(1, 2^{\alpha-1} \bigr) \min\bigl(1, 2^{\beta-1} \bigr) X M^{\alpha-1} N^{\beta-1} \asymp_{\alpha,\beta} X M^{\alpha-1} N^{\beta-1}$$
and $c_1 := \mfrac{\max\bigl(1, 2^{\alpha-1}\bigr) \max\bigl(1, 2^{\beta-1})}{\min\bigl(1, 2^{\alpha-1}\bigr) \min\bigl(1, 2^{\beta-1}\bigr)} = \max \bigl(2^{|\alpha-1|}, 1 \bigr)\max\bigl(2^{|\beta-1|}, 1 \bigr) \geqslant 1$. In particular, $2c_1\lambda_{1,1} = c_{\alpha,\beta} X M^{\alpha-1} N^{\beta-1}$. By Remark~\ref{re:C^2}, the regularity and symmetry hypotheses of Theorem~\ref{th:points_ent} are satisfied, and it suffices to apply Corollary~\ref{cor:application} and simplify the exponents of $M$ and $N$ to conclude.
\end{proof}

\paragraph*{AI disclosure.} Only the free version of Gemini was used to assist in verifying the proofs and enhancing the bibliography, particularly the references \cite{bog34} and \cite{KST54}, which the author was unfamiliar with. The connection to the KST theorem in Remark~\ref{re:KST} is also an idea from this LLM. On the other hand, the four-corners Lemma, which is the cornerstone of this work, is the two-dimensional analog of \cite[(5.8) and (5.9)]{bor20}, and was therefore proven before the advent of AI.


\begin{thebibliography}{99}

\bibitem{bog34} K. B\"{o}gel, Mehrdimensionale Differentiation von Funktionen mehrerer reeller Ver\"{a}nderlichen, \textit{J. Reine Angew. Math.} \textbf{170} (1934), 197--217.

\bibitem{bor20}
O.~Bordell\`{e}s,
\emph{Arithmetic Tales, Advanced Edition}, UTX, Springer, 2020.

\bibitem{Bor21}
O.~Bordell\`{e}s,
Sums of certain fractional parts,
\textit{Period. Math. Hungar.} \textbf{83} (2022), no.~1, 100--107.

\bibitem{BS94}
M.~Branton and P.~Sargos,
Points entiers au voisinage d'une courbe plane à tr\`{e}s faible courbure,
\textit{Bull. Sci. Math.} \textbf{118} (1994), no.~1, 15--28.

\bibitem{filtri96}
M. Filaseta and O. Trifonov,
The distribution of fractional parts with applications to gap results in number theory,
\textit{Proc. London Math. Soc.} \textbf{73}(3) (1996), 241--278.

\bibitem{gho09}
S. Ghorpade and B. Limaye,
\textit{A Course in Multivariable Calculus and Analysis},
Springer, New York, 2009.

\bibitem{GK}
S.~W.~Graham and G.~Kolesnik,
\textit{Van der Corput's Method of Exponential Sums},
London Math. Soc. Lecture Note Ser. \textbf{126},
Cambridge Univ. Press, 1991.

\bibitem{HS95}
M.~N.~Huxley and P.~Sargos,
Points entiers au voisinage d'une courbe plane de classe $C^n$,
\textit{Acta Arith.} \textbf{69} (1995), no.~4, 359--366.

\bibitem{HS06}
M.~N.~Huxley and P.~Sargos,
Points entiers au voisinage d'une courbe plane de classe $C^n$, II,
\textit{Funct. Approx. Comment. Math.} \textbf{35} (2006), 91--115.

\bibitem{KST54}
T.~K\H{o}v\'{a}ri, V.~T.~S\'{o}s and P.~Tur\'{a}n,
On a problem of K. Zarankiewicz,
\textit{Colloq. Math.} \textbf{3} (1954), no.~1, 50--57.

\bibitem{liu07} H.~Liu,
On the estimates of double exponential sums,
\textit{Acta Arith.} \textbf{129} (2007), no.~3, 203--247.

\bibitem{vdC}
J.~G.~van der Corput,
Zahlentheoretische Absch\"{a}tzungen,
\textit{Math. Ann.} \textbf{84} (1921), 53--79.

\end{thebibliography}
\end{document}